\documentclass[11pt]{article}
\usepackage{latexsym} 
\usepackage{amsmath,amssymb,amsfonts}
\usepackage{enumerate} 
\usepackage{enumitem} 
\usepackage{url}
\usepackage{float}

\usepackage{cite}

\usepackage{tikz}

\begin{document}

\title{A new ESN theorem for DRC-semigroups and beyond}
\author{Tim Stokes}

\date{}
\maketitle

\newcommand{\bea}{\begin{eqnarray*}}
\newcommand{\eea}{\end{eqnarray*}}

\newcommand{\ben}{\begin{enumerate}}
\newcommand{\een}{\end{enumerate}}

\newcommand{\bi}{\begin{itemize}}
\newcommand{\ei}{\end{itemize}}

\newcommand{\beq}{\begin{equation}}
\newcommand{\eeq}{\end{equation}}

\newenvironment{proof}{\noindent \textbf{Proof.}\hspace{.7em}}
                   {\hfill $\Box$
                    \vspace{10pt}}

\newcommand{\mc}{\mathcal}

\newtheorem{thm}{Theorem}[section]
\newtheorem{theorem}[thm]{Theorem}
\newtheorem{lem}[thm]{Lemma}
\newtheorem{pro}[thm]{Proposition}
\newtheorem{proposition}[thm]{Proposition}
\newtheorem{cor}[thm]{Corollary}
\newtheorem{corollary}[thm]{Corollary}
\newtheorem{eg}[thm]{Example}
\newtheorem{dfn}[thm]{Definition}
\newtheorem{prodef}[thm]{Proposition/Definition}

\newcommand{\dom}{\mbox{dom}}
\newcommand{\ran}{\mbox{ran}}

\begin{abstract}
We obtain a new ESN-style theorem for a class of biunary semigroups that contains both the class of DRC-semigroups and the class of localisable semigroups introduced by Fitzgerald and Kinyon.  Our approach retains the relative simplicity of Lawson's result relating Ehresmann semigroups to a class of biordered categories, by making use of two binary ``restriction relations" in place of partial orders, though these relations reduce to the two partial orders used in the Ehresmann case.  By abandoning partial orders, there is no longer a need to introduce the machinery of chain categories as in other approaches to DRC-semigroups, but the scope can also be widened beyond DRC-semigroups precisely because partial orders are not required.  
\end{abstract}

\medskip


\section{Introduction}

The ESN theorem shows that an inverse semigroup $S$ can be thought of as a category $C$ equipped with a partial order $\leq$ -- the entire structure of the inverse semigroup can be captured by knowledge of the category and the partial order on it.  Moreover the category is obtained in a very simple way from the semigroup: it has the exact same underlying set, but one need only `remember" certain products, defined via  ``domain" and ``range" operations, and an algebraically defined partial order. 

Of course, the category is not arbitrary and the order is not either -- the category with order must be a so-called inductive groupoid.  But inductive groupoids ar just categories with an order that satisfy certain conditions -- no other structure is required.

The ESN theorem has been generalised many times since.  From our prespective, the most important of these are the generalisation to Ehresmann semigroups as in \cite{lawson1}, and much more recently the further generalisation to DRC-semigroups as in \cite{Swang22} and \cite{East}.  We begin by putting these into a broader context.

For our purposes, a {\em (small) category} is a set equipped with a partial binary operation $\circ$ and two unary operations denoted by $D$ and $R$, satisfying, for all $x,y\in C$,
\ben[label={(C\arabic*)}] 
\item $D(x)\circ x=x$, $x\circ R(x)=x$
\item $R(D(x))=D(x)$, $D(R(x))=R(x)$
\item $x\circ y$ exists if and only if $R(x)=D(y)$
\item if $R(x)=D(y)$ then $D(x\circ y)=D(x)$ and $R(x\circ y)=R(y)$
\item $x\circ (y\circ z)=(x\circ y)\circ z$ whenever the two products are defined.
\een
Denote by $C^0$ the identities of $C$ -- elements of the form $D(s)$ (or equivalently $R(s)$ by the second law), where $s\in C$.
Such a formulation is commonly used in algebra; objects are implicitly defined by the elements of $C^0$.  Though different in form to the definition given in \cite{lawson1}, this definition is easily seen to be equivalent to that one.

In \cite{biaction}, a {\em cat-semigroup} was defined to be a biunary semigroup $(S,\cdot,D,R)$ with the property that $(S,\circ,D,R)$ is a category, where $\circ$ is the so-called {\em cat-product}, given by 
$$s\circ t=st\mbox{ but only when }R(s)=D(t).$$
It is relatively straightforward to give quasi-equational axioms for cat-semigroups, as follows:  for all $x,y\in S$,
\ben
\item  $D(x)x=x=xR(x)$;
\item $D(R(x))=R(x), R(D(x))=D(x)$;
\item $R(x)=D(y)\Rightarrow (D(xy)=D(x)\ \&\ R(xy)=R(y))$.
\een
These laws are given in \cite{biaction}, where it proved useful to generalise this class and define a {\em precat-semigroup} to be a biunary semigroup $(S,\cdot,D,R)$ satisfying only the first two (purely equational) conditions above.  The subset $D(S)=R(S)=\{D(x)\mid x\in S\}$ is the set of {\em projections} of $S$, and is easily seen to consist of idempotent elements.  

A general observation.  Since the axioms for precat-semigroups are left/right symmetric, any result for precat-semigroups has an obvious dual version, obtained by reversing products and switching $D,R$.  This principle will extend to the various subclasses we consider (such as cat-semigroups), which are also left/right symmetric in their definitions.  When we use the terms ``dualise" or ``dually", this is what we are referring to.

The following possible laws prove important:
$$D(xy)=D(xD(y)),\ R(xy)=R(R(x)y)\mbox{ (congruence conditions).}$$

The precat-semigroup $S$ is a {\em DR-semigroup} if it additionally satisfies the following laws:
\bi
\item $D(x)D(xy)=D(xy),\ R(xy)R(y)=R(xy)$ (DR-semiabundance laws)
\item for all $e,f\in D(S)$, $ef=e\Leftrightarrow fe=e$ (reduced property).
\ei
DR-semigroups were introduced in \cite{DRsemi} with this name, although Lawson had defined them in a different but equivalent way much earlier in \cite{lawson1}, using the name ``reduced $U$-semiabundant semigroups".  

On a DR-semigroup, we may define two partial orders as follows:
$$x\leq_r y\Leftrightarrow (x=D(x)y\ \&\ D(x)=D(x)D(y)),$$
$$x\leq_l y\Leftrightarrow (x=yR(x)\ \&\ R(x)=R(y)R(x)).$$

A DR-semigroup is a {\em DRC-semigroup} if it satisfies the congruence conditions.  It is an {\em Ehresmann semigroup} if it is a DRC-semigroup and the projections commute with one-another (and hence form a semilattice), a condition implying the reduced property.

Following \cite{biaction}, a cat-semigroup satisfies the {\em match-up conditions} if 
\bi
\item $R(xD(y))=D(R(xD(y))y)$ and dually, 
\item $D(R(x)y)=R(yD(R(x)y))$,
\ei
which is equivalent to requiring that the cat-product $xD(y)\circ R(xD(y))y$ exists (and equals $xy$), and dually.  As noted in \cite{biaction}, it follows that 
$$xy=xD(R(x)D(y))\circ R(x)D(y)\circ R(R(x)D(y))y$$ 
exists, an observation fundamental to the ESN-style theorem obtained for DRC-semigroups in \cite{East} as well the ESN theorem obtained in \cite{biaction}.  

In \cite{biaction}, it was shown that cat-semigroups satisfying the match-up conditions are precisely precat-semigroups satisfying the congruence conditions together with the laws 
$$R(D(x)D(xy))=D(xy),\ D(R(xy)R(y))=R(xy).$$  
Let us call precat-semigroups as above {\em match-up semigroups}.  

Evidently, DRC-semigroups are match-up semigroups because the congruence conditions and the DR-semiabundance laws hold.

In \cite{lawson1}, the author defined the notions of restriction and corestriction, and these were carried over to DRC-semigroups in \cite{Swang22} and \cite{East}.  In a DRC-semigroup, one can capture $es$ where $e\leq D(s)$ order-theoretically: it is the unique $t\leq_r s$ for which $D(t)=e$.  Dually for $sf$ if $f\leq R(s)$.  

If $\circ$ is the cat-product on the Ehresmann semigroup $S$, we may write $$st=s(R(s)D(t))\circ (R(s)D(t))t,$$ and all of this may be expressed in terms of the structure $(S,\circ,D,R,\leq_r,\leq_l)$, which is a category equipped with two partial orders which agree on $S^0=D(S)$ which forms a meet-semilattice.  Hence, the entire structure of the Ehresmann semigroup $S$ may be recovered from knowledge of all category products and the two partial orders.

It is possible to axiomatically capture the biordered categories arising in this way from Ehresmann semigroups; Lawson called the resulting objects {\em Ehresmann categories} in \cite{lawson1}.  In these, restrictions and corestrictions must exist, along with the meet $e\wedge f$ of any two identities $e$ and $f$, and one can define a {\em pseudoproduct} $\otimes$ as follows:
$$s\otimes t=s|(R(s)\wedge D(t))\circ (R(s)\wedge D(t))|t.$$
The first term is a corestriction by an identity, calculated using the meet in the semilattice of identities, and the second is a restriction.  
If $C$ comes from an Ehresmann semigroup, this simply recovers the product on $S$.  Conversely, if $C$ is an Ehresmann category then $(C,\otimes,D,R)$ is an Ehresmann semigroup, giving rise to precisely $C$ using the restricted product.  Thus, Ehresmann semigroups and Ehresmann categories are essentially the same objects, an observation that can be turned into a category isomorphism by defining appropriate morphisms between the two types of objects. 

Moving to a DRC-semigroup $S$, the semilattice structure of the projections must be replaced by a projection algebra structure.  On $D(S)$, define $e\times f=D(ef)$ and $e*f=R(ef)$; then $(D(S),\times,*)$ is a projection algebra, a type of structure axiomatised by Jones in \cite{jonesDRC}, where it was shown how to build a DRC-semigroup having a given projection algebra of projections.  

One can go on to define biordered categories over projection algebras.  We could attempt to define a pseudoproduct 
$$s\otimes t=s|(R(s)\times D(t))\circ (R(s)*D(t))|t,$$
for all $s,t$, as in the Ehresmann case.  If the category arose from a DRC-semigroup, this would equal $st$, since 
$$sD(R(s)D(t))R(R(s)D(t)t=sD(R(s)D(t))R(s)D(t)R(R(s)D(t)t=sR(s)D(t)t=st.$$
Moreover, the two terms are still corestrictions and restrictions and hence definable within the biordered category.  But unfortunately, the cat-product above does not exist in general!

There are two ways to address this problem.  The first, used in \cite{Swang22}, is to define a partial product that behaves relatively nicely but falls short of being a category product: it is defined ``more often" than the category product in order that the above definition of $s\otimes t$ make sense.  In particular, on any DRC-semigroup $S$, Wang defined $s\circ t=st$ but only when $R(s)=R(s)\times D(t)$ and $D(t)=R(s)*D(t)$: $R(s)=D(t)$ is sufficient for this but not necessary (except in the Ehresmann case).  The resulting partial product still satisfies desirable properties such as $D(s\circ t)=D(s)$, $R(s\circ t)=R(t)$ whenever $s\circ t$ exists.  Then, the above pseudoproduct does exist when $\circ$ is taken to be this generalised category product.  Wang went on to characterise the so-called generalised categories over projection algebras arising from DRC-semigroups in this way,  in \cite{Swang22}.  His results specialise back to give those in \cite{lawson1} when applied to Ehresmann semigroups (where the generalised category is a category). 

The other option is to stick strictly with the category product.  When one does this, one obtains from any DRC-semigroup $S$ a biordered category $(S,\circ,D,R,\leq_r,\leq_l)$, in which restrictions and corestriction exist.  The problem is as we have seen: that the category product $s|(R(s)\times D(t))\circ (R(s)*D(t))|t$ does not exist!  However, the following triple product does exist and equals $st$ for all $s,t\in S$:
$$s|(R(s)\times D(t))\circ R(s)D(t)\circ (R(s)*D(t))|t.$$
The problem becomes that the term $R(s)D(t)$ cannot be expressed in the language of the biordered category over the projection algebra.  Indeed, in principle, the cat-product, projection algebra operations and two partial orders are not sufficient to capture the information in a DRC-semigroup!  

The fix used in \cite{East} is to define an additional functor from a category obtained from the projection algebra that maps into the biordered category; with this extra structure in hand, one can obtain a characterisation of DRC-semigroups as ``chained categories over projection algebras".  One obtains an isomorphism of the categories of semigroups and enriched categories in the usual way: DRC-semigroup homomorphisms correspond to suitable functors between the enriched categories, and so on.  

We here give a third approach that restores the simplicity of Lawson's approach for Ehresmann semigroups without giving up on the use of categories.  The ``sacrifice" is that the two partial orders are replaced by two other kinds of binary relations $\lhd_r,\lhd_l$, defined as follows:
$$x\lhd_r y \Leftrightarrow x=ey\mbox{ for some }e\in D(S),\  x\lhd_l y \Leftrightarrow x=yf\mbox{ for some }f\in D(S).$$
These agree with the natural order on the identities and indeed reduce to the usual partial orders in the Ehresmann case.  We show that DRC-semigroups can be captured by their categories plus projection algebras of identities, together with these two further binary relations.  As with the other two approaches considered here, this approach is equivalent to Lawson's in the special case of Ehresmann semigroups.

In fact, to further support our approach, we shall do things at a much greater level of generality than DRC-semigroups, that includes also the localisable semigroups considered in \cite{fitzkin}, but stays within the class of match-up semigroups.  In this setting, the partial orders used in \cite{East} and \cite{Swang22} are not even available.  We call this bigger class of match-up semigroups {\em weak DRC-semigroups}.

Our results are leveraged using results for biunary semigroups in which one enriches the associated category with a so-called biaction of its identities on its general elements; see \cite{biaction}.  In this setting, rather than using partial orders to assert the existence of restrictions and corestrictions, one instead simply defines an action of identities on general elements, motivated by semigroup products of the form $es,se, e\in D(S), s\in S$.  Thus $e\in D(S)$ acts on $s\in S$ via $s\mapsto es$, and similarly for $s\mapsto se$.  In this way, when obtaining the enriched category that captures the semigroup, one basically must ``remember" all category products but also {\em all} products of the form $es,se$ ($s\in S,e\in D(S)$).  This was the approach used by Fitzgerald and Kinyon in \cite{fitzkin} to connect so-called localisable semigroups with so-called transcription categories, and by Lawson in \cite{lawson2} to connect Ehresmann semigroups to the categories with biaction defined there.  Our approach is to consider the most general type of match-up semigroup in which products of the form $es,se$ can be captured as some types of generalised restrictions and corestrictions, purely in terms of the two restriction relations and the projection algebra structure.

A feature of our approach compared to those of \cite{Swang22} and \cite{East} is that the detailed structure of the projection algebra of identities does not require specification when defining the enriched category counterparts of weak DRC-semigroups.   But the important point is that the entire structure of the weak DRC-semigroup can be captured by the induced category, the two restriction relations, and the two projection algebra operations on the identities, and it is possible to axiomatise the enriched categories so arising.

\section{Weak DRC-semigroups}

Throughout this section, let $S$ be a precat-semigroup satisfying the congruence conditions; hence it is a cat-semigroup, and so $(S,\circ,D,R)$ is a category..

On $S$, we define two {\em restriction relations} as follows. 
$$s\lhd_r t\Leftrightarrow s=et\mbox{ for some }e\in D(S),\  s\lhd_l t\Leftrightarrow s=tf\mbox{ for some }f\in D(S).$$
This is inspired by the work of Stein in \cite{Stein25}, where these relations are defined for DR-semigroups (there called reduced $E$-Fountain semigroups).  

In a DRC-semigroup, $t\lhd_r s$ if and only if $t=D(t)s$, and dually.  This is because, if $t=es$, then $D(t)s=D(es)s=D(es)es=es=t$, and the converse is obvious.  

Even when $S$ is a DRC-semigroup, the restriction relations are neither antisymmetric nor transitive, but they are at least always reflexive (as $x=D(x)x$ for all $x$ and dually).  If  $S$ is an Ehresmann semigroup, they are nothing but the two partial orders defined in \cite{lawson1}, since if $x\lhd_r y$ (where $x,y\in S$), then as we showed for DRC-semigroups, $D(x)y=x$, and so $D(x)=D(D(x)y)=D(D(x)D(y))=D(x)D(y)$, so $x\leq_r y$, and dually.  

We can define two operations on $D(S)$: define $e\times f=D(ef), e*f=R(ef)$; these are exactly the projection algebra operations if $S$ is a DRC-semigroup.  Then we can define the structure $(S,\circ,D,R,\lhd_r,\lhd_l,\times,*)$, in which $\circ$ is the cat-product partial operation on $S$, $D$ and $R$ are unary operations on $S$, $\lhd_r,\lhd_l$ are binary relations on $S$, and $\times,*$ are binary operations on $D(S)\subseteq S$, the identities in the category $(S,\circ,D,R)$.  We would like to capture $S$ as a semigroup using this derived data and no more, and abstractly characterise the enriched categories arising this way.  

Note that in a DRC-semigroup $S$,  for all $s\in S$ and $e\in D(S)$, $D(es)=D(eD(s))=e\times D(s)$, and dually for $se$.  Moreover, if $D(es)=D(fs)$, then $es=D(es)es=D(es)s=D(fs)s=D(fs)fs=fs$, and so it follows that $es$ is the {\em unique} $t\lhd_r s$ such that $D(t)=e\times D(s)$, and dually for $se$.  Hence, we are able to capture the biaction of $D(S)$ on $S$ within the structure $(S,D,R,\lhd_l,\lhd_r,\times,*)$.  Then, because for all $s,t\in S$, we have
$$st=s(R(t)\times D(s))\circ R(t)D(s)\circ (R(t)*D(s))t,$$
the entire structure of the DRC-semigroup $S$ may be captured in terms of the structure $(S,\circ,D,R,\lhd_l,\lhd_r,\times,*)$.

At this point we may content ourselves with this and go on the describe the structures $(S,\circ,D,R,\lhd_l,\lhd_r,\times,*)$ as enriched categories.  Rather than do this, we seek to generalise as much as possible.  Since partial orders are not being used, there is no need to require that the biunary semigroup $(S,\cdot,D,R)$ give rise to them.  However, we do want to replicate the above argument in as much generality as possible.

Because we assume the congruence conditions, it is still the case that $D(es)=e\times D(s)$ and dually.  Beyond that, if we wish to be able to capture $es$, it is necessary to ensure that, for all $s\in S,e\in D(S)$, $es$ is the {\em unique} $t\lhd_r s$ such that $D(t)=e\times D(s)$; evidently for this, we must assume the quasiequation
$$D(es)=D(fs)\Rightarrow es=fs\mbox{ for all }e,f\in D(S), s\in S$$
and its dual.  Let us call a precat-semigroup satisfying the congruence conditions and these two quasiequations a {\em weak DRC-semigroup}.  (Note that $e\in D(S)$ can be written as $D(x),x\in S$, so these truly are quasiequations in the signature of biunary semigroups.)

We also want it to be the case that for all $s,t\in S$,
$$st=sD(R(s)D(t)\circ R(s)D(t)\circ R(R(s)D(t))t,$$
and for this it is necessary and sufficient that $S$ be a match-up semigroup.  As it happens, we need assume nothing further about $S$ because of the following.

\begin{pro}  \label{DR-semiab}
If $S$ is a weak DRC-semigroup, then it is a match-up semigroup, indeed one satisfying the DR-semiabundance conditions.
\end{pro}
\begin{proof} 
It suffices to show the DR-semiabundance conditions.
For $s,t\in S$, $$D(D(s)D(st))=D(D(s)st)=D(st)=D(D(st)D(st)),$$ and so by the first weak DRC-semigroup law, $D(s)D(st)=D(st)D(st)=D(st)$.  Dualise to obtain the other DR-semiabundance condition.
\end{proof}

There is an alternative easy characterisation of weak DRC-semigroups involving only projections.  

\begin{pro}  \label{weakequiv}
Let $S$ be a precat semigroup satisfying the congruence conditions.  Then it is a weak DRC-semigroup if and only if it satisfies the following: for all $e,f,g\in D(S)$,
\bi
\item $D(eg)=D(fg)\Rightarrow eg=fg$
\item $R(ef)=R(eg)\Rightarrow ef=eg$.
\ei
\end{pro}
\begin{proof}
Assume the above laws hold in $S$.  Then if $D(es)=D(fs)$ where $e,f\in D(S)$ and $s\in S$, we have $D(eD(s))=D(fD(s))$ and so $eD(s)=fD(s)$, so 
$$es=(eD(s))s=(fD(s))s=fs.$$  
Now dualise.  The converse is obvious.
\end{proof}

The class of weak DRC-semigroups is defined using a pair of quasiequations.  This is unavoidable, as there are small examples that show the class is not closed under homomorphic images (respecting both the semigroup operation and $D,R$).  According to {\em Mace4}, the smallest examples have five elements.

\section{Some special cases}

\subsection{Weak$^{(1)}$ DRC-semigroups}

In a DRC-semigroup $S$, if $s,t\in S$ are such that $t\lhd_r s$ then $t=es$ for some $e\in D(S)$, and so $D(t)s=D(es)s=D(es)es=es=t$.  It follows that for all $s,t\in S$, $t\lhd_r s$ if and only if $t=D(t)s$, and dually.   This is a desirable property, as it means that the relation  ``$t\lhd_r s$" may be captured purely in terms of $s,t$, without reference to other elements of $S$.  This happens in a larger class than DRC-semigroups.

\begin{pro}  \label{basic}
For the precat-semigroup $S$ satisfying the congruence conditions, the following two conditions are equivalent:
\ben
\item for all $e\in D(S)$, $s\in S$, $t\lhd_r s$ if and only if $t=D(t)s$, and $t\lhd_l s$ if and only if $t=sR(t)$;
\item for all $e,f\in D(S)$, $D(ef)f=ef=eR(ef)$.  
\een
\end{pro}
\begin{proof}
Suppose the first condition holds.  Now for all $e,f\in D(S)$, $ef\lhd_r f$ by definition, and so $ef=D(ef)f$.  Dualising yields the second condition.

Conversely, assume the second condition.  Then if $s,t\in S$ are such that $t\lhd_r s$, we have $t=es$ for some $e\in D(S)$, and so $D(t)s=D(es)s=D(eD(s))D(s)s=eD(s)s=es=t$.  Dualising gives the first condition.
\end{proof}

Let us call a precat-semigroup $S$ satisfying the congruence conditions and the above equivalent conditions a {\em weak$^{(1)}$ DRC-semigroup}.  

It is immediate that if $S$ is a DRC-semigroup, then it is indeed a weak$^{(1)}$ DRC-semigroup.  Furthermore, we have the following.

\begin{pro}
Every weak$^{(1)}$ DRC-semigroup is a weak DRC-semigroup.
\end{pro}
\begin{proof}
Let $S$ be a weak$^{(1)}$ DRC-semigroup.  If $e,f\in D(S)$ and $s\in S$ are such that $D(es)=D(fs)$, then $es=(eD(s))s=D(eD(s))D(s)s=D(es)s$, and so also $fs=D(fs)s=D(es)s=es$.  Now dualise to yield the result.
\end{proof}

The class of weak$^{(1)}$ DRC-semigroups is a variety, unlike the more general class of weak DRC-semigroups.  It is also much larger than the class of DRC-semigroups, and indeed seems to contain most of the interesting families of examples of weak DRC-semigroups that are not DRC-semigroups.  For example, we have the following.  

\begin{pro}   \label{bandeg}
Any band $S$ in which $D(x)=R(x)=x$ for all $x\in S$ is a weak$^{(1)}$ DRC-semigroup, and is a DRC-semigroup if and only if it is a semilattice.  
\end{pro}
\begin{proof}
All the weak$^{(1)}$ DRC-semigroup conditions are easily checked.  If $D(S)$ is reduced, then for all $e,f\in D(S)$, $e(ef)=ef$, so the reduced property implies that $(ef)e=ef$, and by symmetry, $e(fe)=fe$, so $ef=fe$, so $D(S)$ is a semilattice. 
\end{proof}

Note that the only cat-products in $S$ are of the form $e\circ e$ where $e\in S=D(S)$, the remaining products arising as generalised restrictions/corestrictions (and indeed the semigroup product also coincides with the two operations on projections).  An example of this form gives rise to a minimal weak$^{(1)}$ DRC-semigroup that is not a DRC-semigroup: the left zero semigroup on two elements, with $D(x)=x$ for all $x$; evidently, $D(S)$ is not a semilattice.

This family of examples admits a significant generalisation, based on the work in \cite{fitzkin}.  There, the authors defined a {\em localisable semigroup} to be (in our terms) a precat-semigroup satisfying the congruence conditions in which $D(S)$ is a band (that is, $D(S)$ is closed under multiplication).  Ehresmann semigroups are then nothing but localisable semigroups in which $D(S)$ is a semilattice.  The work in \cite{fitzkin}, which was generalised in \cite{biaction}, featured an ESN-style theorem making use of so-called trnascription categories, which are categories with biaction in the sense of \cite{biaction} satisfying certain additional rather strong conditions. 
 
Localisable semigroups satisfy the laws $D(es)=eD(s)$ and $R(se)=R(s)e$ for all $s\in S, e\in D(S)$, which capture the fact that $D(S)$ is a band.  From these we see that for all $e,f\in D(S)$, $D(ef)f=eff=ef$ and dually, and so by Proposition \ref{basic}, we obtain the following.

\begin{pro} Every localisable semigroup is a weak$^{(1)}$ DRC-semigroup. \end{pro}

Note that $S$ is both localisable and a DRC-semigroup if and only if $D(S)$ is reduced and a band, which forces it to be a semilattice as in Proposition \ref{bandeg}, which is to say that $S$ is Ehresmann.

\begin{cor}  \label{locEhr}
In a localisable semigroup, $\lhd_r,\lhd_l$ are quasiorders, which are partial orders if and only if $S$ is Ehresmann, in which case they agree with $\leq_r,\leq_l$ as defined above. 
\end{cor}
\begin{proof} 
Suppose $S$ is a localisable semigroup.   If $x\lhd_r y\lhd_r z$ then $x=ey,y=fz$ for some $e,f\in D(S)$, and so $x=efz$  with $ef\in D(S)$, so $x\lhd_r z$; dually for $\lhd_l$.  Hence, both are transitive and so are quasiorders.   

It remains to show that $\lhd_r,\lhd_l$ are partial orders if and only if $S$ is Ehresmann.  If they are partial orders then $\lhd_r,\lhd_l$ are antisymmetric, so in particular, $e=ef,f=fe$ imply $e=f$ for all $e,f\in D(S)$.  So, since $(efe)(fe)=efe$ and $(fe)(efe)=fefe=fe$, we have $efe=fe$, and then dually we also obtain that $efe=ef$, and so $ef=fe$, and so $S$ is Ehresmann.  The converse is well-known.
\end{proof}

\subsection{More examples}

\begin{eg} Regular semigroups.   \label{regex} \end{eg}

One place to look for weak$^{(1)}$ DRC-semigroups that are not DRC-semigroups is amongst generalised DRC-semigroups, which often arise from regular semigroups.  First, we need to consider generalised DR-semigroups, which were defined in \cite{gendom} by replacing the reduced property of $D(S)$ in the DR-semigroup definition with the so-called {\em pre-reduced property}:
\bi
\item $ef=e,fe=f\Rightarrow e=f,\ ef=f,fe=e\Rightarrow e=f.$
\ei
The pre-reduced property is equivalent to the property that the usual right and left quasiorders on the set of idempotents $D(S)$ are both partial orders, which is implied by the reduced property.  There are generalised DR-semigroups that are not DR-semigroups.

An attractive feature of generalised DR-semigroups is that all may be obtained from so-called $E$-semiabundant semigroups, which are defined using generalised Green's relations determined by a particular set of idempotents $E$.  There are also order-theoretic ways to define generalised DR-semigroups using $E$.  For the details, we refer the reader to \cite{gendom}.

We shall define a {\em generalised DRC-semigroup} to be a generalised DR-semigroup satisfying the congruence conditions.  Requiring the congruence conditions seems like a rather special condition, but it arises naturally in the setting of regular semigroups, or more generally in the setting of abundant semigroups (which we do not consider here).

Thus, let $S$ be a regular semigroup such that we may choose $E\subseteq E(S)$ with the property that for all $x\in S$ there is a unique $e\in E$ such that $(e,x)\in {\mc R}$, and a unique $f\in E$ such that $(x,f)\in {\mc L}$.  This will give an example of a generalised DR-semigroup using the construction described above, and it is easily seen to satisfy the congruence conditions and hence be a generalised DRC-semigroup.  Following \cite{gendom}, we say such $S$ is a {\em DR-regular} generalised DRC-semigroup.  (Examples include any $*$-regular semigroup $S$, although these are DRC-semigroups as well.)

Generalised DRC-semigroups need not be weak$^{(1)}$ DRC-semigroups, even if they are DR-regular.  However, they often are.  We next present a minimal example of a DR-regular generalised DRC-semigroup that is a weak$^{(1)}$ DRC-semigroup but not a DRC-semigroup ($D(S)$ is not reduced).  (This fact as well as those to follow were easily discovered using {\em Mace4}, \cite{P9M4}.)

Let $S$ be the band in which $S=\{e,f,g,a,b\}$ and multiplication is defined as follows:

$$	\begin{array}{c|ccccc}
	\cdot&e&f&a&b&g\\
	\hline
	e&e&e&e&b&b\\
	f&a&f&a&g&g\\
	a&a&a&a&g&g\\
	b&e&e&e&b&b\\
	g&a&a&a&g&g\\
	\end{array}.
	$$
Verification that this is indeed a semigroup is routine, because it can be faithfully represented as partial transformations of the the set $\{1,2,3,4\}$, as follows: let 
$$e=\{(1,2),(2,2),(3,2)\},\ a=\{(2,2),(3,2)\},\ b=\{(1,3),(2,3),(3,3)\},$$
$$g=\{(2,3),(3,3)\},\ f=\{(2,2),(3,2),(4,4)\}.$$  
That the above is the correct multiplication table is easily verified.  

Now let $E=\{e,f,g\}$, a subset having a unique member in each ${\mc R}$-class and a unique member in each ${\mc L}$-class, as can be seen by noting that the ${\mc R}$-classes are $\{a,g\},\{b,e\},\{f\}$ and the ${\mc L}$-classes are $\{a,e\},\{b,g\},\{f\}$.  Define $D,R$ as above, so that $D(a)=R(b)=g$ and $R(a)=D(b)=e$; then the result is a DR-regular generalised DRC-semigroup in which $D(S)=E$, as in Example \ref{regex}.  It is routine to check that $S$ is a weak$^{(1)}$ DRC-semigroup.  
But $(S,\cdot,D,R)$ is not a DRC-semigroup since $D(S)$ is not reduced: $ef=e$ yet $fe=a$ (and indeed $fg=g$ yet $gf=a$).  Nor is it localisable because $D(S)$ is evidently not a band.

\begin{figure}[H]
\begin{tikzpicture}[yscale=0.8, xscale=1] 


    \draw[thick, blue!70!black] (0,0) ellipse (7cm and 5cm);
    \node[blue!70!black, font=\large\bfseries] at (0,4.5) {match-up};


    \draw[thick, blue!70!black] (0,0) ellipse (5.5cm and 3.5cm);
    \node[blue!70!black, font=\large\bfseries] at (0,3) {weak DRC};

    \draw[thick, blue!80!black] (0,0) ellipse (4cm and 2cm);
    \node[blue!80!black, font=\bfseries] at (0,1.3) {weak$^{(1)}$ DRC};


    \draw[thick, blue!90!black] (-1.1,-0.5) ellipse (1.6cm and 1.0cm);
    \node[blue!90!black, font=\small] at (-1.8,-0.5) {localisable};

    \draw[thick, blue!90!black] (1.1,-0.5) ellipse (1.6cm and 1.0cm);
    \node[blue!90!black, font=\small] at (1.8,-0.5) {DRC};

    \node[blue!95!black, font=\small] at (0,-0.5) {Ehresmann};
\end{tikzpicture}
\caption{Venn diagram for the main classes considered here}\label{Venn}
\end{figure}
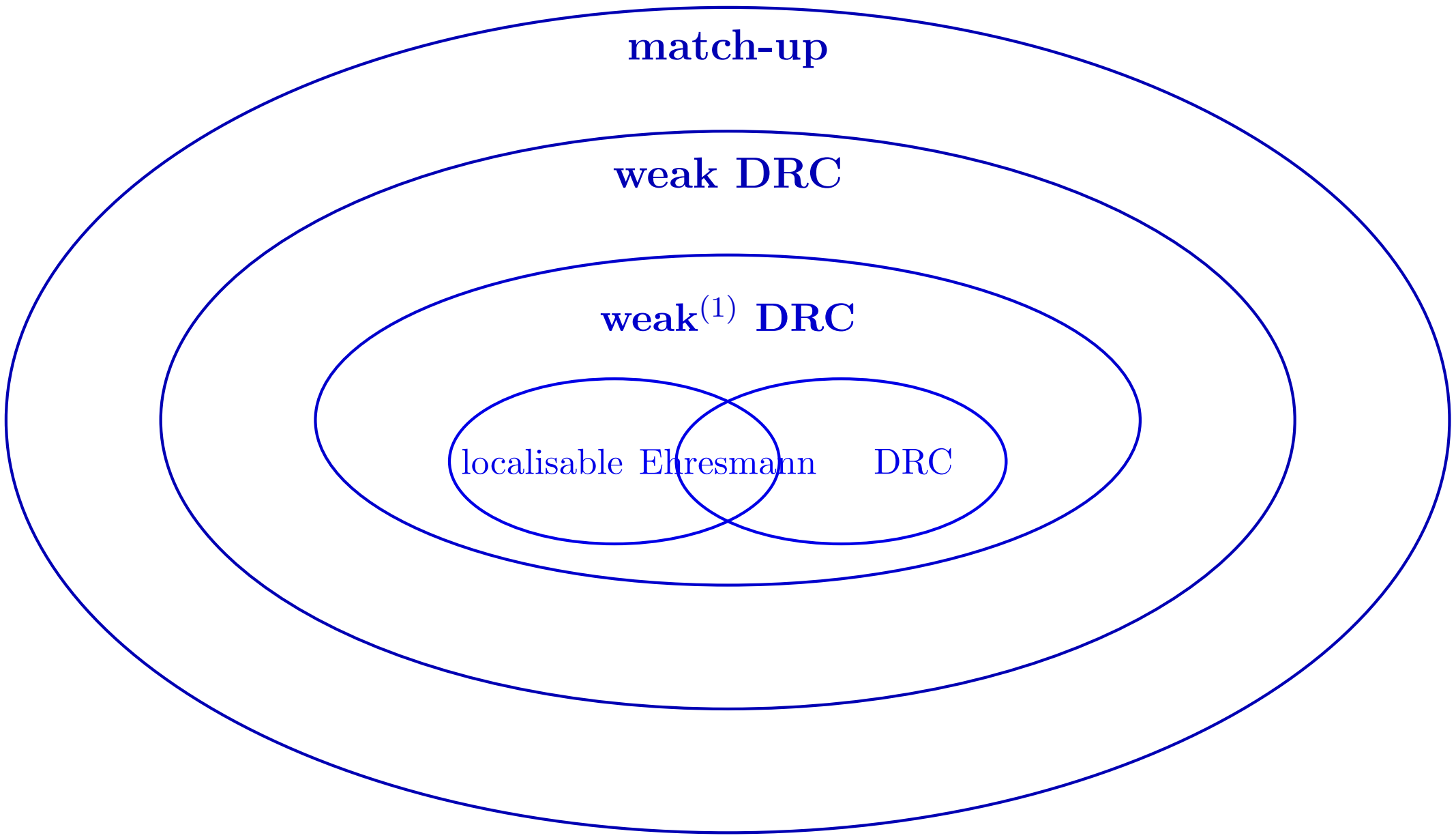

We give a pictorial representation of the most important classes under discusssion in Figure \ref{Venn}.
\bigskip

It is of interest to consider small examples.  Recall that a minimal weak DRC-semigroup having a homomorphic image which is not a weak DRC-semigroup has five elements; of course, this cannot be a weak$^{(1)}$ DRC-semigroup as otherwise all its homomorphic images would be weak$^{(1)}$ DRC-semigroups and hence weak.  In fact, no smaller weak DRC-semigroup fails to be a weak$^{(1)}$ DRC-semigroup.  Yet a minimal weak DRC-semigroup that fails to be a DRC-semigroup has only two elements, and this can be chosen to be a weak$^{(1)}$ DRC-semigroup.

So it appears that weak$^{(1)}$ DRC-semigroups are relatively typical amongst weak DRC-semigroups, certainly compared to DRC-semigroups.  In light of this, it is perhaps surprising that there are many varieties intermediate between the classes of weak and weak$^{(1)}$ DRC-semigroups.

\subsection{Weak$^{(n)}$ DRC-semigroups}

The purpose of requiring that $s\lhd_r t$ if and only if $s=D(s)t$ in a weak$^{(1)}$ DRC-semigroup was to permit a clean equational description of the class of biunary semigroups.  The weak$^{(1)}$ DRC-semigroup definition says that ``$s=D(z)t$ for some $z\in S$ (that is, $s\lhd_r t$) if and only if $s=D(s)t$" and dually, and these conditions were shown to be equivalent to equational laws.  In general, any law for precat-semigroups of the form ``$s=D(z)t$ for some $z\in S$ if and only if $s=F(s,t)t$", where $F(s,t)$ is an algebraic expression in $s,t$, is easily seen to be equivalent to an equation ``$D(z)t=F(D(z),t)t$".  Of course, the dual applies too.   

An easy generalisation of the weak$^{(1)}$ DRC-semigroup laws that fits this template is to require that $s\lhd_r t$ if and only if $s=D(D(s)t)t$ (so that $F(s,t)=D(D(s)t)$), and $s\lhd_l t$ if and only if $s=tR(tR(s))$.  Let us call a precat-semigroup satisfying the congruence conditions along with the above a {\em weak$^{(2)}$ DRC-semigroup}.  A generalisation beckons.

Let $S$ be a precat-semigroup and define, for all $s\in S$, the mapping $\phi_f:D(S)\rightarrow D(S)$ as follows: $\phi_f(e)=D(ef)$; dually, define $\psi_e(f)=R(ef)$.  For $n>0$, define $\phi_f^n$ in the obvious way as the $n$-fold composite of $\phi_f$ with itself, and similarly for $\psi_f^n$; in particular, $\phi_f^0$ is the identity map on $D(S)$.

For $n>0$, we say that a precat-semigroup is a {\em weak$^{(n)}$ DRC-semigroup} if it satisfies the congruence conditions and the laws
\bi
\item $s\lhd_r t$ if and only if $s=\phi^{n-1}_{D(t)}(D(s))t$ for all $s,t\in S$, and
\item $s\lhd_l t$ if and only if $s=t\psi^{n-1}_{R(t)}(R(s))$ for all $s,t\in S$.
\ei

This agrees with the existing definitions of weak$^{(1)}$ DRC-semigroups and weak$^{(2)}$ DRC-semigroups, as if $n=1$ we obtain $s\lhd_r t$ if and only if $s=\phi^0_{D(t)}(D(s))t=D(s)t$ and dually, and if $n=2$ we obtain $s\lhd_r t$ if and only if $s=\phi^1_{D(t)}(D(s))t=D(D(s)D(t))t=D(D(s)t)t$.  Each class is a variety, by the earlier argument, as the classes are defined by quasiequations of the form $s=D(z)t\Rightarrow s=F(s,t)t$ (where $F(s,t)=\phi^0_{D(t)}(D(s))$) and dually.  However, we can express the equations needed purely in terms of the projections.

\begin{pro}  \label{equ}
Suppose the precat-semigroup $S$ satisfies the congruence conditions, and $n>0$. Then $S$ is a weak$^{(n)}$ DRC-semigroup if and only if it satisfies the laws
$$\phi_f^{n}(e)f=ef=e\psi_e^{n}(f)\mbox{ for all }e,f\in D(S).$$ 
\end{pro}
\begin{proof}
Suppose $S$ is a weak$^{(n)}$ DRC-semigroup.  Then since $ef\lhd_r f$, we have that $ef=\phi^{n-1}_f(D(ef))f=\phi^{n-1}_f(\phi_f(e))f=\phi^n_f(e)f$.  Now dualise.

Conversely, suppose that for all $e,f\in D(S)$, $\phi_f^{n}(e)f=ef =e\psi_e^{n}(f)$.  If $s\lhd_r t$ then $s=et$ for some $e\in D(S)$, 
so $D(s)=D(et)=D(eD(t))=\phi_{D(t)}(e)$, and so 
\bea
\phi^{n-1}_{D(t)}(D(s))t &=& \phi^{n-1}_{D(t)}(\phi_{D(t)}(e))t\\
&=& \phi^{n}_{D(t)}(e)t\\
&=&\phi^{n}_{D(t)}(e)D(t)t\\
&=&eD(t)t\\
&=&et\\
&=&s.
\eea
Now dualise.
\end{proof}

\begin{pro}
For all $n$, if $S$ is a weak$^{(n)}$ DRC-semigroup then it is a weak DRC-semigroup.
\end{pro}
\begin{proof}
Suppose $D(es)=D(fs)$ for some $e,f\in D(S)$ and $s\in S$.  Then $D(eD(s))=D(fD(s))$, and so $\phi_{D(s)}(e)=\phi_{D(s)}(f)$, so 
$\phi^n_{D(s)}(e)=\phi^n_{D(s)}(f)$, and so $\phi^n_{D(s)}(e)D(s)=\phi^n_{D(s)}(f)D(s)$, so $eD(s)=fD(s)$, and so $es=fs$.  Dualise.
\end{proof}

Let ${\mc C}_n$ be the class of weak$^{(n)}$ DRC-semigroups for all $n>0$.  
There are some easily established relationships between the classes ${\mc C}_n$, following from Proposition \ref{equ}.  A weak$^{(n)}$ DRC-semigroup $S$ satisfies $\phi_f^{n}(e)f=ef$ and its dual, so 
$$\phi_f^{n+1}(e)=D(\phi_f^{n}(e)f)=D(ef)=\phi_f(e),$$
and dually.  From this it is easy to see  that if $m$ divides $n$, then ${\mc C}_m$ is contained in ${\mc C}_n$, so in particular, ${\mc C}_1$ is contained in all ${\mc C}_n$.  Moreover, for all $m,n>0$, ${\mc C}_n\cap {\mc C}_m={\mc C}_{gcd(n,m)}$, as follows easily from the Euclidean algorithm.  Small examples show that, at least for small $m,n$, no further relationships exist between these classes.  

For each $n$, the class ${\mc C}_n$ is properly contained within the class of weak DRC-semigroups, as the latter class is a proper quasivariety, as noted earlier.  Indeed, the existence of a five-element weak DRC-semigroup with homomorphic images that are not weak DRC-semigroups, noted earlier, shows that there are finite weak DRC-semigroups that cannot be weak$^{(n)}$ for any $n$.  

In Figure \ref{Venn}, all the classes of weak$^{(n)}$ DRC-semigroups for $n>1$ have boundaries occupying the space between the boundaries of the weak$^{(1)}$ DRC-semigroups and the weak DRC-semigroups.  It is an open problem to show that the classes ${\mc C}_n$ are all distinct.

\section{The full ESN theorem for weak DRC-semigroups}

We now set about axiomatising the enriched categories obtained from weak DRC-semigroups, and showing that the category they form is isomorphic to the category of weak DRC-semigroups. As we go, we consider the subcase of weak$^{(1)}$ DRC-semigroups, since it admits some simplifications to the axioms for the associated categories, as well as leading to special cases for the classes of localisable and DRC-semigroups.  We leave it to the interested reader to obtain the straightforward variants for weak$^{(n)}$ DRC-semigroups for $n>1$.

\subsection{Weak DRC-categories}

A structure $(C,\circ,D,R,\lhd_r,\lhd_l,\times,*)$ is called a {\em weak DRC-category} if $(C,\circ,D,R)$ is a category, $(C^0,\times,*)$ is an algebra with two binary {\em identity operations}, and $\lhd_r,\lhd_l$ are two reflexive binary relations on $C$ we call {\em restriction relations}, such that the following laws hold.
\ben[label={(WC\arabic*)}] 
\item For all $s,t\in C$, $s\lhd_r s$ and $s\lhd_l s$.
\label{refl}
\item  For all $s,t,u\in C$: \label{Deq}
\ben
\item if $s\lhd_r u, t \lhd_r u$ and $D(s)=D(t)$, then $s=t$;
\item if $s\lhd_l u$, $t \lhd_l u$ and $R(s)=R(t)$, then $s=t$. 
\een
\item For all $s_1,s_2,t_1,t_3\in C$ for which $R(s_1)=D(s_2)$, $R(t_1)=D(t_2)$:  \label{comp}
\ben
\item if $s_1\lhd_r t_1$ and $s_2\lhd_r t_2$ then $s_1\circ s_2\lhd_r t_1\circ t_2$;
\item if $s_1\lhd_l t_1$ and $s_2\lhd_l t_2$ then $s_1\circ s_2\lhd_l t_1\circ t_2$.  
\een
\item For all $s,t\in C$: \label{otoP} 
\ben
\item if $s\lhd_r t$ then $R(s)\lhd_r R(t)$;
\item if $s\lhd_l t$ then $D(s)\lhd_l D(t)$.  
\een

\item For all $s\in C$ and $e\in C^0$: \label{rest}
\ben 
\item there exists a (necessarily unique by \ref{Deq}) $t\lhd_r s$ such that $D(t)=e\times D(s)$, the {\em generalised restriction of $s$ to $e$}, denoted $e|s$;  
\item there exists a (necessarily unique) $u\lhd_l s$ such that $R(u)=R(s)*e$, the {\em generalised corestriction of $s$ to $e$}, denoted $s|e$.
\een

\item For all $s,t\in C$:  \label{exrest}  
\ben
\item if $s\lhd_r t$ then there is $e\in C^0$ such that $s=e|t$;
\item if $s\lhd_l t$ then there is $e\in C^0$ such that $s=t|e$.
\een

\item For all $e,f\in C^0$, $e|f$ is the same whether it is interpreted as a generalised restriction or generalised corestriction.  \label{same}
\item For all $s\in C$ and $e,f\in C^0$, $e|(s|f)=(e|s)|f$;  \label{partassoc}
\item For all $s\in C$ and $e,f\in C^0$: \label{final}
\ben
\item if $e\lhd_r f$ then $e|(f|s)=e|s$;
\item if $e\lhd_l f$ then $(s|f)|e=s|e$. 
\een
\een

The above laws bear some resemblance to those used in \cite{lawson1} to define Ehresmann categories.  There may be some redundancy in these laws, but they are certainly sufficient for our purposes.

In contrast to previous approaches for DRC-semigroups (see \cite{Swang22} and \cite{East}), {\em no laws are assumed of $(C^0,\times,*)$}. It may well be possible to characterise these identity algebras, as is done for DRC-semigroups in terms of projection algebras; we leave this to further work.  Such laws are simply not needed here, and will follow from the above axioms, exploiting the facts that $e\times f=D(e|f)$ and $e*f=R(e|f)$ as in \ref{rest} and \ref{same}.

Meanwhile, here are some useful facts that we use later.

\begin{lem}  \label{projlaws}
Let $C$ be a weak DRC-category.  Then for all $e,f\in C^0$:
\ben
\item $e|e=e$, so $e\times e=e*e=e$;
\item $e\lhd_r f$ implies $e=e|f$ and so $e=e\times f$, and $e\lhd_l f$ implies $e=f|e$ and so $e=f*e$;
\item $e\times(e\times f)=e\times f$ and $(e*f)*f=e*f$;
\item $e|(e\times f)=e\times f$, $(e*f)|f=e*f$. 
\een
\end{lem}
\begin{proof}
Suppose $e,f\in C^0$.  

Then $e\lhd_l e$ and so there is $g\in C^0$ such that $e|g=e$ by \ref{exrest}.  So, as $e\lhd_r e$, by \ref{final}, we have that $e|e=e|(e|g)=e|g=e$. Now apply $D,R$ to both sides and use \ref{rest} to establish the first claim in full.

Next, suppose $e\lhd_r f$.  Then $e=g|f$ for some $g\in C^0$, so as above, 
\bea
e&=& e|e\mbox{ as just shown}\\
&=&e|(g|f)\\
&=&e|(g|(f|f))\\
&=&e|(g|f)|f)\mbox{ by \ref{partassoc}}\\
&=&e|(e|f)\\
&=&(e|e)|f\mbox{ by \ref{partassoc}}\\
&=&e|f.
\eea
Again, apply $D,R$ to both sides and use \ref{rest}.

Next, we have that $e|(e|f)=e|f$ as above, so 
$$e\times f=D(e|f)=D(e|(e|f))=e\times D(e|f)=e\times (e\times f),$$
upon applying \ref{Deq} twice.  Now dualise.

Finally, $e|(e\times f)\lhd_r e\times f$, but as $D(e|(e\times f))=e\times (e\times f)=e\times f=D(e\times f)$, we have by \ref{Deq} that $e|(e\times f)=e\times f$.  Dually, $(e*f)|f=e*f$.
\end{proof}

\subsection{From weak DRC-semigroups to weak DRC-categories}  \label{semitocat} 

\begin{pro} 
Let $S$ be a weak DRC-semigroup.  Then $(S,\circ,D,R,\lhd_r,\lhd_l,\times,*)$ is a weak DRC-category.
\end{pro}
\begin{proof}
Of course, $C=(S,\circ,D,R)$ is a category in which $C^0=D(S)$, as $S$ is at least a cat-semigroup.

If $s\lhd_r u, t \lhd_r u$ and $D(s)=D(t)$, then $s=eu$, $t=fu$ for some $e,f\in D(S)$. Hence, $D(eu)=D(fu)$, so by the weak DRC-semigroup property, $s=eu=fu=t$, establishing the first part of \ref{Deq}; dualise to get the second.

For \ref{comp}, suppose $R(s_1)=D(s_2), R(t_1)=D(t_2)$.  If $s_1\lhd_r t_1$ and $s_2\lhd_r t_2$ then $s_1=e_1t_1$ and $s_2=e_2t_2$ for some $e_1,e_2\in D(S)$.
Hence, using DR-semiabundance (Proposition \ref{DR-semiab}),
$$s_1=s_1R(s_1)=s_1R(e_1t_1)=s_1R(e_1t_1)R(t_1)=s_1R(s_1)D(t_2)=s_1D(t_2).$$
Hence, $R(R(s_1)D(t_2))=R(s_1D(t_2))=R(s_1)=R(R(s_1)R(s_1))$, so by the weak DRC-semigroup property, $R(s_1)D(t_2)=R(s_1)R(s_1)=R(s_1)$.  Hence, $D(s_2)D(t_2)=D(s_2)=D(e_2t_2)$, and so 
$D(D(s_2)D(t_2))=D(D(e_2t_2))$, that is, $D(D(s_2)t_2)=D(e_2t_2)$, so $D(s_2)t_2=e_2t_2=s_2$ by the weak DRC-semigroup property, and so 
$$s_1s_2=s_1D(s_2)t_2=s_1R(s_1)t_2=s_1t_2=e_1t_1t_2,$$
and so $s_1\circ s_2=s_1s_2\lhd_r t_1t_2=t_1\circ t_2$.  Now dualise to get the other half. 

If $s\lhd_r t$ then $s=et$, so by DR-semiabundance,
$$R(s)=R(et)=R(et)R(t)=R(s)R(t),$$
so $R(s)\lhd_r R(t)$.  Dualise this to show that \ref{otoP} holds.

For all $s\in C$ and $e\in D(S)$,  $es\lhd_r s$, and $D(es)=D(eD(s))=e\times D(s)$, establishing the first half of \ref{rest} with $e|s=es$ (unique by \ref{Deq}).  Dualise for the second.

Now for $e,f\in D(S)$, $e|f$ is $ef$,  whether it is interpreted as a generalised restriction or corestriction, establishing \ref{same}.  Clearly, \ref{partassoc} follows from associativity of multiplication in $S$.

Finally, for all $s\in C$ and $e,f\in D(S)$ for which $e\lhd_r f$, we have $e=gf$ for some $g\in D(S)$, so $ef=gff=gf=e$, and so $e|(f|s)=e(fs)=(ef)s=es=e|s$. Dualise to establish \ref{final}. 
\end{proof}

\subsection{From weak DRC-categories to weak DRC-semigroups}  \label{catosemi}

We now go the other way.  Throughout this subsection, assume $C$ is a weak DRC-category.  On $C$, we wish to define a pseudoproduct $\otimes$ as follows: for all $s,t\in C$, 
$$s\otimes t=s|(R(s)\times D(t))\circ R(s)|D(t)\circ (R(s)*D(t))|t.$$
To show that this makes sense and gives a weak DRC-semigroup, we leverage results in \cite{biaction}, by first showing that by defining a biaction of $C^0$ on  $C$ by using generalised restriction and generalised corestriction, we obtain a category with biaction satisfying the needed conditions as in \cite{biaction}, sufficient to ensure that $\otimes$ as above is well-defined and that $(C,\otimes,D,R)$ is a match-up semigroup.  The relevant laws for categories with biaction are as follows:
\ben[label={(TC\arabic*)}]  
\item For $e,f\in C^0$, $e|f$ does not depend on which way the action is interpreted. 
\item For all $a\in C$, $D(a)|a = a$ and $a|R(a) = a$.
\een 
\ben[label={(TC4)}]  
\item For all $a,b\in C$, if $a\circ b$ exists then for all $e\in C^0$, 
\ben 
\item so does $(e|a)\circ R(e|a)|b$, and $e|(a\circ b)=(e|a)\circ R(e|a)|b$;
\item so does $a|D(b|e)\circ b|e$, and $(a\circ b)|e=a|D(b|e)\circ b|e$.
\een
\label{TC4}
\een
\ben[label={(TC6)}]
\item For all $e,f\in C^0$ and $a\in C$, $(e|a)|f = e|(a|f)$.
\een
\ben[label={(TC7)}] 
\item For all $a,b\in C$, 
\ben
\item $e|(a|D(b)\circ R(a|D(b))|b)=(e|a|D(b))\circ ((R(e|a|D(b))|b)$ and
\item $(a|D(R(a)|b) \circ R(a)|b)|e=(a|D(R(a)|b|e))\circ (R(a)|b|e)$.
\een
\een

Note that terms such as $e|a|D(b)$ in (TC7) are well-defined by virtue of (TC6).

\begin{lem}
Defining a biaction on $C$ via generalised restriction and corestriction, it satisfies the above biaction laws.
\end{lem}
\begin{proof}
Now (TC1) follows by assumption.  For (TC2), if $a\in C$, then $D(a)|a$ is the unique $t\lhd_r a$ for which $D(t)=D(a)\times D(a)=D(a)$; but $t=a$ satisfies the two conditions and so by \ref{Deq}, $a=D(a)|a$.  Dually, $a=a|R(a)$.

For \ref{TC4} (a), suppose $a\circ b$ exists (so that $R(a)=D(b)$) and $e\in C^0$.  Then, as $e|a\lhd_r a$, we have $R(e|a)\lhd_r R(a)$ by \ref{otoP}, and so  $R(e|a)=R(e|a)\times R(a)$ by Lemma \ref{projlaws}.  Then $D(R(e|a)|b)=R(e|a)\times D(b)=R(e|a)\times R(a)=R(e|a)$, and so $e|a\circ R(e|a)|b$ exists.  We must show it equals $e|(a\circ b)$.  Now by \ref{rest}, $e|a\lhd_r a$ and $R(e|a)|b\lhd_r b$, so by \ref{comp}, $e|a\circ R(e|a)|b\lhd_r a\circ b$.  But $e|(a\circ b)\lhd_r a\circ b$ also.  Now, $D(e|a\circ R(e|a)|b)=D(e|a)=e\times D(a)$, whereas $D(e|(a\circ b))=e\times D(a\circ b)=e\times D(a)$ also, so by \ref{Deq}, $e|(a\circ b)=e|a\circ R(e|a)|b$.  Dually for \ref{TC4} (b).

(TC6) is one of our assumed laws.

For (TC7) (a), the two products exist because of the biaction properties already shown, as noted in the proof of Proposition 4.17 in \cite{biaction}.  Now $e|a|D(b)=e|(a|D(b))\lhd_r a|D(b)$ and so $R(e|a|D(b))\lhd_r R(a|D(b))$ by \ref{otoP}.  Hence, by \ref{final}, $R(e|a|D(b))|(R(a|D(b))|b)=R(e|a|D(b))|b$.  Now we simply apply (TC4) (a) with $a$ replaced by $a|D(b)$ and $b$ replaced by $R(a|D(b))|b$ to give 
\bea
e|(a|D(b)\circ R(a|D(b))|b)&=&e|(a|D(b))\circ R(e|(a|D(b)))|(R(a|D(b))|b)\\
&=&e|(a|D(b))\circ R(e|(a|D(b)))|b,
\eea
as required.  Now dualise to get (TC7) (b).
\end{proof}

From Corollary 4.15 and Proposition 4.17 in \cite{biaction}, we obtain the following.

\begin{cor}  \label{ismatchup}
Let $C$ be a weak DRC-category and for all $s,t\in C$, define
$$s\otimes t=s|(R(s)\times D(t))\circ R(s)|D(t)\circ (R(s)*D(t))|t.$$
This is well-defined and $(C,\otimes,D,R)$ is a match-up semigroup.
\end{cor}

Most of the work has now been done but we have some more laws to check, starting with a further useful fact involving the pseudoproduct as defined in Corollary \ref{ismatchup} applied to identities.

\begin{lem}  \label{ef}
Suppose $C$ is a weak DRC-category.  For all $e,f\in C^0$, $e\otimes f=e|f$.
\end{lem}
\begin{proof}
Let $e,f\in C^0$.
Then by Lemma \ref{projlaws}, $$e\otimes f=e|(e\times f)\circ e|f\circ (e*f)|f=(e\times f)\circ e|f\circ e*f=e|f,$$ 
since $e\times f,e*f\in C^0$. 
\end{proof}
.
 
\begin{thm}
The algebra $(C,\otimes,D,R)$ is a weak DRC-semigroup.
\end{thm}
\begin{proof}
Suppose $e,f,g\in C^0$ are such that $D(e\otimes g)=D(f\otimes g)$.  Then by the previous lemma,  $D(e|g)=D(f|g)$.  But $e|g\lhd_r g$ and $f|g\lhd_r g$, so by \ref{Deq}, $$e\otimes g=e|g=f|g=f\otimes g.$$  
Dualise and then use Proposition \ref{weakequiv} to obtain that $(C,\otimes,D,R)$ is a weak DRC-semigroup.
\end{proof}

\subsection{Back and forth}  

\begin{thm}  \label{mutinv}
The constructions of Sections \ref{semitocat} and \ref{catosemi} are mutually inverse.
\end{thm}
\begin{proof}
Starting with a weak DRC-semigroup $S$, we need only show that the pseudoproduct on the derived weak DRC-category
agrees with semigroup multiplication.  But for any $s,t\in S$, 
$$s\otimes t =sD(R(s)D(t))R(s)D(t)R(R(s)D(t))t=sR(s)D(t)t=st.$$

Starting with a weak DRC-category $(C,\circ,D,R,\lhd_r,\lhd_l,\otimes,*)$, in the derived DRC-category of the derived weak DRC-semigroup, the category product is unchanged, as are $D,R$.  Moreover, if $\lhd_r',\lhd_l'$ are the derived restriction relations, then for all $e\in C^0$ and $y\in C$, we have
\bea
e\otimes y&=&e|(e\times D(y))\circ e|D(y)\circ (e*D(y))|y\\
&=&e|(e\times D(y))\circ e|D(y)\circ (e*D(y))|y\\
&=&(e\times D(y))\circ e|D(y)\circ (e*D(y))|y \mbox{ (using Lemma \ref{projlaws})}\\
&=&e|D(y)\circ (e*D(y))|y \mbox{ (as $e\times D(y)\in C^0$)}\\
&=&e|D(y)\circ R(e|D(y))|y\mbox{ by \ref{rest})}\\
&=&e|(D(y)\circ y)\mbox{ (using (TC4(a)))}\\
&=&e|y.
\eea
Since $x\lhd_r y$ if and only if $x=e|y$ for some $e\in C^0$, and $x\lhd_r' y$ if and only if $x=e\otimes y$ for some $e\in C^0$, it now follows immediately that these two relations coincide.  Dually, $x\lhd_l' y$ if and only if $x\lhd_l y$.

We must show the derived $\times$ coincides with the original on $C^0$.  But for all $e,f\in C^0$, by Lemma \ref{ef}, $D(e\otimes f)=D(e|f)=e\times f$.  Dually, $R(e\otimes f)=e*f$. 
\end{proof}

\subsection{The category isomorphism}

All that remains is to show that morphisms agree in the two categories.  We need to define these first.  

If $S,T$ are precat-semigroups, we say $f:S\rightarrow T$ is a {\em DR-morphism} if it is a semigroup homomorphism respecting $D,R$; of course we are mainly interested in the case where $S,T$ are weak DRC-semigroups.     The class of precat-semigroups forms a category when equipped with DR-morphisms, a full subcategory of which is the class of weak DRC-semigroups (and within that, the subcategory of weak$^{(n)}$ DRC-semigroups for all $n>0$).

If $C,D$ are weak DRC-categories, we say a $f:C\rightarrow D$ is a {\em weak DRC-functor} if it is a functor that preserves the restriction relations and restricts to a morphism $f:C^0\rightarrow D^0$ that respects the identity operations.  Weak DRC-functors are obviously closed under composition, so the class of weak DRC-categories becomes a category when equipped with weak DRC-functors.  

Weak DRC-functors preserve generalised restrictions and corestrictions.

\begin{lem}  \label{restlem}
Suppose $C,D$ are weak DRC-categories with $f:C\rightarrow D$ a weak DRC-functor.  Then for all $e\in C^0, s\in C$, $f(e|s)=f(e)|f(s)$ and $f(s|e)=f(s)|f(e)$.
\end{lem}
\begin{proof}
For $e\in C^0$, $e=D(e)$ and so $f(e)=f(D(e))=D(f(e))$, so $f(e)\in D^0$, so $f(e)|f(s)$ and $f(s)|f(e)$ make sense.  Then $f(e|s)\lhd_r f(s)$, and 
$$D(f(e|s))=f(D(e|s))=f(e\times D(s))=f(e)\times f(D(s))=f(e)\times D(f(s))=D(f(e)|f(s)),$$ 
and since $f(e)|f(s)\lhd_r f(s)$, by \ref{Deq}, we obtain that $f(e|s)=f(e)|f(s)$.  Dualise to obtain that $f(s|e)=f(s)|f(e)$.
\end{proof} 

\begin{thm}
The category of weak DRC-categories is isomorphic to the category of weak DRC-semigroups.
\end{thm}
\begin{proof}
Because of Theorem \ref{mutinv}, it suffices to show that whether one views the objects as weak DRC-semigroups or categories, the two notions of morphism coincide.  

Suppose $f:S\rightarrow T$ is a DR-morphism between weak DRC-semigroups $S,T$.  Then in the derived weak DRC-category, of course the category product and identity operations will be preserved, and if $s\lhd_r t$ then $s=D(s)t$, so $f(s)=f(D(s)t)=D(f(s))f(t)$, so $f(s)\lhd_r f(t)$, and dually for $\lhd_l$.  So $f$ is a weak DRC-functor.

Suppose $f:C\rightarrow D$ is a weak DRC-functor between weak DRC-categories $C,D$.  Then of course $D,R$ are preserved, and if $s,t\in C$, then
\bea
f(s\otimes t)&=&f(s|(R(s)\times D(t))\circ R(s)|D(t)\circ (R(s)*D(t))|t)\\
&=&f(s|(R(s)\times D(t)))\circ f(R(s)|D(t))\circ f((R(s)*D(t))|t)\\ 
&=&f(s)|f(R(s)\times D(t))\circ f(R(s))|f(D(t))\circ f(R(s)*D(t))|f(t)\mbox{ by Lemma \ref{restlem}}\\ 
&=&f(s)|((R(f(s))\times D(f(t)))\circ R(f(s))|D(f(t))\circ (R(f(s))*D(f(t)))|f(t)\\ 
&=& f(s)\otimes f(t),
\eea
as required. 
\end{proof}

In the five-element example given in Example \ref{regex}, aside from cat-products of the form $D(s)\circ s$ or $s\circ R(s)$, the only category products that exist are $a\circ b=g$ and $b\circ a=e$ (hence, $a,b$ are mutually inverse and define an isomorphism between the ``objects" $e,f$ in the usual category sense).  The algebraic structure on $D(S)$ is given as follows:
$$	\begin{array}{c|ccc}
	\times&e&f&g\\
	\hline
	e&e&e&e\\
	f&g&f&g\\
	g&g&g&g\\
	\end{array}
\quad
\begin{array}{c|ccc}
	*&e&f&g\\
	\hline
	e&e&e&g\\
	f&e&f&g\\
	g&e&e&g\\
	\end{array}.
	$$

As an example, we consider the computation of $a\otimes a$.  First, observe that only $b\lhd_r g$ and $g\lhd_r g$, and that $b$ is the unique $t\lhd_r g$ for which $D(t)=e\times D(g)=e\times g=e$, and so $R(a)|D(a)=e|g=b$; in the same way we see that only $e\lhd_l e$ and $b\lhd_l e$, and so $b$  is the unique $t\lhd_l e$ for which $R(t)=R(e)*g=e*g=g$, and so $e|g=b$ as computed this second way, agreeing with the first as it should.  Moreover,
$f,a,g\lhd_l a$, but the only $t$ such that $R(t)*e=R(a)*e=e*e=e$ is $a$, so $a|e=a$.  Similarly, $g|a=a$.  Hence, as expected, 
\bea
a\otimes a&=&a|(R(a)\times D(a))\circ R(a)|D(a)\circ (R(a)*D(a))|a\\
&=&a|(e\times g)\circ e|g\circ (e*g)|a\\
&=&a|e\circ e|g\circ g|a\\
&=&a\circ b\circ a\\
&=&a\circ e\\
&=&a.
\eea

\subsection{Special case: weak$^{(1)}$ DRC-semigroups}

Next, we consider the weak DRC-categories that correspond to weak$^{(1)}$ DRC-semigroups.  To that end, we call the weak DRC-category $C$ a {\em weak$^{(1)}$ DRC-category} if it satisfies the following:

\ben[label={(WC$^{(1)}$)}]
\item For all $s,t\in C$: \label{dom}  
\ben
\item if $s\lhd_r t$ then $D(s)=D(s)\times D(t)$;
\item if $s\lhd_l t$ then $R(s)=R(t)*R(s)$; 
\een
\een

\begin{pro}  \label{oto}  
Suppose $(C,\circ,D,R,P,\lhd_r,\lhd_l)$ is a weak$^{(1)}$ DRC-category, with $s,t\in C$. If $s\lhd_r t$ then $s=D(s)|t$, 
and dually, if $s\lhd_l t$ then $s=t|R(s)$.
\end{pro}
\begin{proof}
Suppose $s\lhd_r t$.  Then $D(s)=D(s)\times D(t)$.  But $D(s)|t\lhd_r t$ and $D(D(s)|t)=D(s)\times D(t)$ so by \ref{Deq}, we must have $s=D(s)|t$.   
Now dualise.
\end{proof}

Hence, \ref{exrest} is redundant for weak$^{(1)}$ DRC-categories.

\begin{pro}
The correspondence between weak DRC-semigroups and weak DRC-categories specialises to one between weak$^{(1)}$ DRC-semigroups and weak$^{(1)}$ DRC-categories.
\end{pro}
\begin{proof}
If $S$ is a weak$^{(1)}$ DRC-semigroup and $s\lhd_r t$, then $s=D(s)t$, so $$D(s)=D(D(s)t)=D(D(s)D(t))=D(s)\times D(t),$$
and dually, so we obtain \ref{dom} in the corresponding weak DRC-category.

If the weak DRC-category is weak$^{(1)}$, then we wish to show that so too is the weak DRC-semigroup $(C,\otimes,D,R)$, that is, that
$D(e\otimes f)\otimes f=e\otimes f=e\otimes R(e\otimes f)$ for all $e,f\in C^0$.  
First note that $e\times f=e\times (e\times f)$ from Proposition \ref{projlaws}. But $e|f\lhd_r f$ by \ref{rest}, so $D(e|f)=D(e|f)\times f$ by \ref{dom}, and so by \ref{rest}, $e\times f=(e\times f)\times f$.  Hence, because $(e\times f)|f\lhd_r f$, $e|f\lhd_r f$, and 
$D((e\times f)|f)=(e\times f)\times f=e\times f=D(e|f)$, we have $(e\times f)|f=e|f$ by \ref{Deq}, and so by Lemma \ref{ef},
$$D(e\otimes f)\otimes f=D(e|f)\otimes f=(e\times f)\otimes f=(e\times f)|f=e|f=e\otimes f,$$
as required.  Dualise to obtain $e\otimes f=e\otimes R(e\otimes f)$.
\end{proof}

As noted previously, weak$^{(1)}$ DRC-semigroups generalise both DRC-semigroups and localisable semigroups.  We now present specialisations of our main results for each of these two subclasses.

\subsection{Special case: DRC-semigroups}

DRC-semigroups are simply weak DRC-semigroups in which $D(S)$ is reduced: for all $e,f\in D(S)$, we have $ef=f$ if and only if $fe=f$.  It is now easy to define a DRC-category: it is a weak DRC-category $C$ in which, for all $e,f\in C^0$, $e|f=f$ if and only if $f|e=f$ (equivalently, it is a weak$^{(1)}$ DRC-category with this property).  These will of course be equivalent to the chained projection categories defined in \cite{East}, as both are equivalent to DRC-semigroups.  

Ehresmann categories can likewise be defined to be weak DRC-categories (weak$^{(1)}$ DRC-categories) in which $e|f=f|e$ for all identities $e,f$; as a consequence, the restriction relations can be shown to be partial orders and all of the properties of Ehresmann categories as in \cite{lawson1} must follow.

\subsection{Special case: localisable semigroups}

We next specialise our results to the case in which the ``middle term" $R(x)D(y)$ is not needed in the triple category product representation of arbitrary semigroup products. The class to which this applies turns out to be localisable semigroups, but we do not assume this at the outset.

In \cite{biaction}, the so-called {\em strong match-up conditions}, were considered for cat-semigroups.  These stipulate that, for all $x,y$, the cat-product $xD(y)\circ R(x)y$ exists and equals $xy$.  It was shown that the precat-semigroup $S$ is a cat-semigroup satisfying these conditions if and only if it satisfies the congruence conditions plus 
\bi
\item $R(ef)=D(ef)$ for all $e,f\in D(S)$, and
\item $xy=xD(y)R(x)y$ for all $x,y\in S$.
\ei
It was shown in \cite{biaction} that every cat-semigroup satisfying the strong match-up conditions also satisfies the match-up conditions, and that in this case, for all $x,y\in S$, we have
$xy=xD(y)\circ R(x)y$, where $\circ$ is the cat-product.  

Localisable semigroups satisfy these conditions, but the converse fails, as shown in \cite{biaction}.  Furthermore, not all cat-semigroups satisfying the strong match-up conditions are weak DRC-semigroups (the smallest counterexample has six elements).  Here, the relevant fact is the following.

\begin{pro}  \label{local}
Let $S$ be a weak DRC-semigroup.  The following are equivalent.
\ben
\item $S$ satisfies $R(ef)=D(ef)$ for all $e,f\in D(S)$; 
\item for all $x,y\in S$, the cat-product $xD(R(x)D(y))\circ R(R(x)D(y))y$
exists; 
\item $S$ is a localisable semigroup.
\een
In this case, the cat-product in the second part equals $xy$.
\end{pro}
\begin{proof} Assume (1).  Then for all $e,f\in D(S)$, using the assumed law and by Proposition \ref{DR-semiab},
$$R(eR(ef))=R(eD(ef))=D(ef)=R(ef),$$
so by the weak property, $ef=eR(ef)=eD(ef)=D(ef)$.  Hence, $D(S)$ is a band and so $S$ is localisable.  So (3) holds.

If (3) holds, then $R(x)D(y)\in D(S)$, so in the triple product $xD(R(x)D(y))\circ R(x)D(y)\circ R(R(x)D(y))y$, the middle term can be omitted as it is an identity.

Finally, if (2) holds then $R(xD(R(x)D(y)))=D(R(R(x)D(y))y)$, so we have that
$R(R(x)D(R(x)D(y)))=D(R(R(x)D(y))D(y))$, so $$R(D(R(x))D(R(x)D(y)))=D(R(R(x)D(y))R(D(y))),$$ 
and so by Proposition \ref{DR-semiab}, $D(R(x)D(y))=R(R(x)D(y))$, establishing (1).
\end{proof}

We can easily axiomatise those weak DRC-categories corresponding to localisable semigroups: they are those weak$^{(1)}$ DRC-categories in which, for all $e,f\in C^0$, $e\times f=e*f$: the two operations on the identities coincide.  Let us call such a weak DRC-category a {\em localisable category}.  These must be equivalent to the transcription categories defined in \cite{fitzkin}, since both are equivalent to localisable semigroups.

As noted earlier, $\lhd_r,\lhd_l$ are quasiorders in the localisable case, and indeed partial orders in the Ehresmann case, equal to the partial orders used by Lawson in \cite{lawson1}, as in Corollary \ref{locEhr}.  It therefore seems likely that there will be an axiomatisation of the class of weak DRC-categories corresponding to localisable semigroups that is much closer in its form to the definition of Ehresmann categories given in \cite{lawson1}.

\section{Open questions}

There is a well-known characterisation of the projection algebras of DRC-semigroups, first established in \cite{jonesDRC} by Jones.  In \cite{East}, it was shown how to build a DRC-semigroups freely from a projection algebra.  It would be of interest to extend these results to weak DRC-semigroups and their various special cases.

\vspace{2cm}

\noindent Tim Stokes\\
Department of Mathematics\\
University of Waikato\\
Hamilton 3216\\
New Zealand.\\
email: tim.stokes@waikato.ac.nz

\end{document}